\documentclass[10pt]{article}
\usepackage[T1]{fontenc}
\usepackage{amsthm, amsmath, amssymb, amsfonts, url, booktabs, tikz, setspace, fancyhdr, bm}
\usepackage{hyperref}
\usepackage{geometry}
\usepackage{enumerate}
\usepackage[shortlabels]{enumitem}
\usepackage[babel]{microtype}
\usepackage[english]{babel}
\usepackage[capitalise]{cleveref}
\usepackage{cite}
\usepackage{comment}
\usepackage{bbm}
\usepackage{csquotes}
\usepackage{mathabx}
\usepackage{tikz}
\usepackage{graphicx}
\usepackage{float}
\usepackage{diagbox}

\newtheorem{theorem}{Theorem}[section]
\newtheorem{prop}[theorem]{Proposition}
\newtheorem{lemma}[theorem]{Lemma}
\newtheorem{problem}[theorem]{Problem}
\newtheorem{cor}[theorem]{Corollary}
\newtheorem{conj}[theorem]{Conjecture}
\newtheorem{claim}[theorem]{Claim}

\newtheorem{observation}[theorem]{Observation}

\theoremstyle{definition}
\newtheorem{defn}[theorem]{Definition}
\newtheorem*{defn-non}{Definition}

\newtheorem{ques}[theorem]{Question}

\def\co{\mathrm{co}}
\def\vc{\boldsymbol{v}}
\def\s{\boldsymbol{s}}
\def\u{\boldsymbol{u}}
\def\B{\mathcal{B}}

\newcounter{propcounter}

\newenvironment{poc}{\begin{proof}[Proof of claim]
}{\end{proof}}

\usepackage{todonotes}

\newcommand{\ex}{\mathrm{ex}}

\renewcommand{\mod}{\mathbin{\mathrm{mod}}}

\title{Layered vanishing hypergraphs have zero codegree Tur\'an density}
\author{Laihao Ding\thanks{School of Mathematics and Statistics, and Key Laboratory of Nonlinear Analysis \& Applications (Ministry of Education), Central China Normal University, Wuhan 430079, China. Supported by the Fundamental Research Funds for the Central Universities (CCNU25JCPT031, XJ2026006601).
 Email: dinglaihao@ccnu.edu.cn.}
\and Jie Han \thanks{School of Mathematics and Statistics and Center for Applied Mathematics, Beijing Institute of Technology, Beijing, China. Email: han.jie@bit.edu.cn.}
\and Suyun Jiang\thanks{School of Artificial Intelligence, Jianghan University, Wuhan, Hubei, China. Supported by Hubei Provincial Natural Science Foundation of China (2025AFB666), National Natural Science Foundation of China (11901246) and China Scholarship Council.
Email: jiang.suyun@163.com.}
\and
Ander Lamaison\thanks{Universidad P\'ublica de Navarra, Edificio Las Encinas, Campus de Arrosad\'ia, 31006 Pamplona, Spain.
Email: ander.lamaison@unavarra.es.}
\and
Hong Liu \thanks{Academy of Mathematics and System Science, Chinese Academy of Science, Beijing, 100190, China; Extremal Combinatorics and Probability Group (ECOPRO), Institute for Basic Science (IBS), Daejeon, South Korea.
Supported by IBS-R029-C4.
Email: liuhong@amss.ac.cn.}
}

\date{}

\begin{document}


\maketitle
\begin{abstract}
For a $k$-uniform hypergraph (or simply $k$-graph) $F$, the codegree Tur\'{a}n density $\pi_{\co}(F)$ is the supremum over all $\alpha$ such that there exist arbitrarily large $n$-vertex $F$-free $k$-graphs $H$ in which every $(k-1)$-subset of $V(H)$ is contained in at least $\alpha n$ edges. In this paper, we study the problem of what $k$-graphs $F$ satisfy $\pi_{\co}(F)=0$. Introducing the so-called layered vanishing order, we prove that any $k$-graph $F$ with a layered vanishing order satisfies that $\pi_{\co}(F)=0$. This generalizes the result for $3$-graphs that any layered $3$-graph $F$ with vanishing uniform Tur\'{a}n density satisfies that $\pi_{\co}(F)=0$. Furthermore, using this result, we characterize tight subgraphs of a $k$-uniform tight cycle which have zero codegree Tur\'{a}n density.
Our proof relies on a Ramsey-type theorem for $\vc$-partite $k$-graphs and an extension of the graph distribution approach.

\end{abstract}

\section{Introduction}

We begin with some basic notations and definitions. Given an integer $k\geq 2$, a $k$-\emph{uniform hypergraph} $H$ (or \emph{k-graph} for short) is a pair $H=(V(H),E(H))$, where $V(H)$ is a finite set of vertices and $E(H)\subseteq V(H)^{(k)}:=\{S\subseteq V(H): |S|=k\}$ is a set of edges. As usual, 2-graphs are simply called graphs.
Given a set $S\subseteq V(H)$, the \textit{link} of $S$ in $H$, denoted by $L_H(S)$, is the set $\{e\setminus S: S\subseteq e\in E(H)\}$, and $|L_H(S)|$ is called the \textit{degree} of $S$ (in $H$), denoted by $d_{H}(S)$. We will abuse the notation of $L_H(S)$ by viewing it as the $(k-|S|)$-graph induced by these edges in $L_H(S)$.
Given $1\leq \ell\leq k-1$, the \textit{minimum $\ell$-degree} of $H$, denoted by $\delta_{\ell}(H)$, is defined as the minimum of $d_H(S)$ over all $\ell$-subsets $S$ of $V(H)$.
In particular, $\delta_1(H)$ and $\delta_{k-1}(H)$ are commonly referred to as the \textit{minimum degree} and \textit{minimum codegree} of $H$, respectively. We will write $\delta(H)$ for $\delta_1(H)$ and $\delta_{\co}(H)$ for $\delta_{k-1}(H)$.

Given an integer $t>0$,
a vector $\boldsymbol{v}=(x_1,x_2,\ldots,x_{|\boldsymbol{v}|})\in \mathbb{Z}^{|\boldsymbol{v}|}$ is a \textit{$t$-vector} if $\sum_{i=1}^{|\boldsymbol{v}|}x_i=t$ and $x_i\geq0$ for $1\leq i\leq |\boldsymbol{v}|$, where $|\boldsymbol{v}|$ is the length of the vector $\boldsymbol{v}$.
Further, a $t$-vector is \textit{positive} if all its coordinates are positive.
A $k$-vector is a $(k-1,1)$-vector if one of its coordinates is $1$.
Given a set $X$ with a partition $\mathcal{P}=\cup_{i=1}^{r} X_i$ and a subset $S$ of $X$, the \textit{index vector} of $S$ is $(|S\cap X_1|,|S\cap X_2|,\ldots,|S\cap X_{r}|)=:\boldsymbol{\mathrm{i}}_{\mathcal{P}}(S)$, and we also say that $S$ is an $\boldsymbol{\mathrm{i}}_{\mathcal{P}}(S)$-subset of $X$.
For $k\geq 2$ and a positive $k$-vector $\boldsymbol{v}$, a $k$-graph $H$ is said to be \textit{$\boldsymbol{v}$-partite} if there is a partition
$V_1\cup V_2\cup\cdots\cup V_{|\boldsymbol{v}|}$ of $V(H)$ such that every edge of $H$ is a $\vc$-subset of $V(H)$, and we call this partition a \textit{$\vc$-partition} of $V(H)$.
Further, we use $H[V_i]$ to denote the hypergraph on $V_i$ with the edge set $\{e\cap V_i:e\in E(H)\}$, and call it the \textit{projection} of $H$ on $V_i$.
A $\boldsymbol{v}$-partite $k$-graph $H$ is \textit{complete} if $E(H)$ consists of all $\vc$-subsets of $V(H)$,
and we use $K^{\boldsymbol{v}}_n$ to denote the complete $\boldsymbol{v}$-partite $k$-graph with each part of size $n$.


\subsection{Background}
Given a $k$-graph $F$, the \emph{Tur\'{a}n number} of $F$, denoted by ${\rm ex}(n,F)$, is the maximum number of edges over all $n$-vertex $k$-graphs which contain no copy of $F$. Within the field of extremal combinatorics, Tur\'an-type problems represent one of the most important topics of study, dating back to the theorems of Mantel and Tur\'an in the early 20th century.  Targeting on the limit behavior, one may define the \emph{Tur\'{a}n density}
$$\pi(F):=\lim\limits_{n\to \infty}\frac{\ex(n,F)}{\binom{n}{k}}.$$
A standard averaging argument shows that this limit always exists.
While Tur\'{a}n densities are well-understood for graphs (i.e., $2$-graphs), determining the Tur\'{a}n density of a $k$-graph is extremely difficult for $k\geq 3$. For example, despite much effort and countless attempts, determining the Tur\'{a}n density of the $3$-graph on four vertices with four edges, denoted by $K_4^{(3)}$, is still one of the major open problems in extremal combinatorics,  with Erd\H{o}s~\cite{erdosreward} offering a $\$500$ reward for a solution.

The Tur\'{a}n density $\pi(F)$ can also be viewed asymptotically as the largest (normalized) minimum degree of an $F$-free $k$-graph, i.e.~the supremum over all $d$ such that there are arbitrarily large $n$-vertex $F$-free $k$-graphs $H$ with $\delta(H)\geq d{n \choose k-1}$. Recently, the codegree Tur\'{a}n density, a natural variation of the Tur\'{a}n density, has received considerable attentions and has been widely studied.
For a $k$-graph $F$, the \textit{codegree Tur\'{a}n number} $\ex_{\co}(n,F)$ is the maximum $\delta_{\co}(H)$ an $n$-vertex $F$-free $k$-graph $H$ can admit, and the \textit{codegree Tur\'{a}n density} $\pi_{\co}(F)$ is defined as
$$\pi_{\co}(F):=\lim\limits_{n\to \infty}\frac{\ex_{\co}(n,F)}{n}.$$
The existence of the limit was shown by Mubayi and Zhao \cite{mubayi2007co}. It is easy to see that $\pi_{\co}(F)\leq\pi(F)$ for any $k$-graph $F$. In particular, $\pi_{\co}(F)=\pi(F)$ when $F$ is a graph.

For $k\geq3$, similar to the Tur\'{a}n density, determining the codegree Tur\'{a}n density of a $k$-graph seems also very difficult in general. In the late 1990s, Nagle \cite{K43-nagle} and Czygrinow and Nagle \cite{K43nagle} conjectured that $\pi_{\co}(K_4^{(3)-})=\frac{1}{4}$ and $\pi_{\co}(K_4^{(3)})=\frac{1}{2}$, respectively. The $\pi_{\co}(K_4^{(3)-})$ case was only recently settled by Falgas-Ravry, Pikhurko, Vaughan and Volec \cite{K43-codegree} via the flag algebra technique. There are few sporadic 3-graphs whose codegree Tur\'an densities are known: the Fano plane~\cite{mubayi2005co}, $F_{3,2}$ with $V(F_{3,2})=[5]$ and $E(F_{3,2})=\{123,124,125,345\}$~\cite{falgas2015codegree}, $3$-uniform tight cycles of length at least ten ~\cite{tightcycle,Ma}, and $3$-uniform tight cycles of length at least five with an edge removed~\cite{piga2022codegree}.

Recall that Erd\H{o}s \cite{partite} characterized the family of $k$-graphs with vanishing Tur\'{a}n density, that is, $\pi(F)=0$ if and only if $F$ is a $k$-partite $k$-graph. This naturally motivates the following similar characterization problem concerning codegree Tur\'an density.
\begin{problem}\label{chac}
 For $k\geq 3$, characterize all $k$-graphs $F$ with $\pi_{\co}(F)=0$.
\end{problem}

Due to the recent result by Piga and Sch\"{u}lke \cite{piga2023hypergraphs} that the codegree Tur\'{a}n density can be arbitrarily close to zero for $k$-graphs with $k\geq3$, this characterization problem seems to be very challenging, as to get the chracterization $\mathcal{P}$ of this family of $k$-graphs, one has to construct infinitely many $k$-graphs $H$ of linear minimum codegree such that $H$ does not satisfy property $\mathcal{P}$ while possessing property $\mathcal{P}$ locally, which is quite different from the known characterization of $k$-graphs with the Tur\'{a}n density or other variations being zero. A recent result in ~\cite{ding20243} shows that the property $\mathcal{P}$ seems much more complicated than the one for the family of hypergraphs with vanishing Tur\'an density.

\begin{theorem}[\cite{ding20243}]\label{3-graph}
If $F$ is a layered
$3$-graph with vanishing uniform Tur\'{a}n density, then $\pi_{\co}(F)=0$.
\end{theorem}

They also \cite{ding20243} showed that the vanishing uniform Tur\'{a}n density condition is necessary, and further proposed the following conjecture,  which was recently confirmed by Yang, Fang and Chen \cite{klayer} and King, Piga, Sales and Sch\"ulke \cite{3layer}.
\begin{conj}[\cite{ding20243}]\label{characterization}
   For a $3$-graph $F$, $\pi_{\co}(F)=0$ if and only if $F$ is a layered $3$-graph and its uniform Tur\'{a}n density is zero.
\end{conj}

In this paper, we investigate Problem \ref{chac} for $k$-graphs and generalize \cref{3-graph} to all $k$-graphs by introducing the layered vanishing order. Further, using our result, we provide several families of $k$-graphs with vanishing codegree Tur\'{a}n density.

\subsection{Layered vanishing order}
Given a set $S$, a \textit{labeling} $\sigma$ of $S$ is a mapping $\sigma: S\rightarrow \mathbb{N}$, and $\sigma^{-1}(i)$ is the set $\{x\in S~:~\sigma(x)=i\}$. For a subset $T\subset S$, we use $\sigma|_{T}$ to denote the labeling of $T$ such that $\sigma|_T(x)=\sigma(x)$ for any $x\in T$. Further, if a labeling is injective, then we call it an \textit{ordering}. To state our main result, we still need the following notations.

\begin{defn}[Vanishing order]
 Given a $k$-graph $F$ and an ordering $\sigma$ of $V(F)$, we call $\sigma$ a \textit{vanishing order} of $F$ if there is a coloring $\varphi:V(F)\rightarrow[k]$ such that for any edge $e=\{v_1,v_2,\ldots,v_k\}\in E(F)$ with $\sigma(v_1)<\sigma(v_2)<\cdots<\sigma(v_k)$, we have $\varphi(v_i)=i$ for any $1\leq i\leq k$.
\end{defn}
 One can easily check that a $k$-graph $F$ has a vanishing order if and only if $F$ is $k$-partite. Given a set $S$, an ordering $\sigma$ of $S$ and a $k$-graph $F$ with $V(F)\subseteq S$, we say that $F$ is \textit{vanishing under $\sigma$} if $\sigma|_{V(F)}$ is a vanishing order of $F$. Note that for a $k$-graph $F=\bigcup_{i=1}^{m}F_i$ and an ordering $\sigma$ of $V(F)$, it may hold that every $F_i$ is vanishing under $\sigma$ while $F$ is not vanishing under $\sigma$, where every $F_i$ is a $k$-graph and $F=\bigcup_{i=1}^{m}F_i$ means that $V(F)=\bigcup_{i=1}^{m}V(F_i)$ and $E(F)=\bigcup_{i=1}^{m}E(F_i)$.

 The following notation generalizes the layered $3$-graph defined in~\cite{ding20243}.

\begin{defn}[Layered $k$-graphs]\label{layer}
Given a $k$-graph $F$, a labeling of $V(F)$, denoted by $f$, is a \textit{layered labeling} of $F$ if for any two edges $e,e'\in E(F)$, it holds that

\stepcounter{propcounter}
\begin{enumerate}[label = \rm({\bfseries \Alph{propcounter}\arabic{enumi}})]            \item\label{uniquemax} $|\left\{v\in e:f(v)=\max f(e)\right\}|=1$,
\item\label{fixmax} $f(e)=f(e')$ if $\max f(e)=\max f(e')$ or $|f(e)\cap f(e')|\geq k-1$, and
\item\label{addtional} $f(e)\cap f(e')=\max f(e)$ if $\max f(e)\in f(e')$ and $ f(e)\neq f(e')$,
\end{enumerate}

\noindent where $f(e)$ denotes the multiset $\{f(v):v\in e\}$. Further, we say that $F$ is a \textit{layered $k$-graph} if it has a layered labeling.
\end{defn}

Note that the subgraph of a layered $k$-graph induced by all the edges with the same maximum label is a $\vc$-partite $k$-graph for some positive $(k-1,1)$-vector $\vc$.
So, roughly speaking, a layered $k$-graph is constructed by `gluing' several $\vc$-partite $k$-graphs together in a `suitable' way for some different positive $(k-1,1)$-vectors $\vc$.
In \cite{ding20243}, the layered labeling for $3$-graphs is defined only with \ref{uniquemax} and \ref{fixmax}.
Indeed, one can easily verify that \ref{uniquemax} and \ref{fixmax} actually imply \ref{addtional} for $3$-graphs. So our definition for $k=3$ is in agreement with the definition of layered $3$-graphs in \cite{ding20243}.

Given a layered $k$-graph $F$ equipped with a layered labeling $f$, we say that an ordering $\sigma$ of $V(F)$ \textit{respects} the labeling $f$ if for any $u,v\in V(F)$, $\sigma(u)<\sigma(v)$ if $f(u)<f(v)$. For any $v\in V(F)$, $L_{F,f}^i(v)$ is the projection of all of the edges $e$ on $f^{-1}(i)$ with $f(v)=\max f(e)$, that is, $L_{F,f}^i(v)=\left\{f^{-1}(i)\cap e:v\in e, f(v)=\max f(e)\right\}$.

\begin{defn}[Layered vanishing order]
Given a layered $k$-graph $F$ and an ordering $\sigma$ of $V(F)$, we call $\sigma$ a \textit{layered vanishing order} of $F$ if $\sigma$ respects some layered labeling $f$ of $F$ and $L_{F,f}^{i}(v)$ is vanishing under $\sigma$ for every $v\in V(F)$.
\end{defn}

In \cite{ding20243}, it is implicitly proved  that for a layered $3$-graph, its uniform Tur\'{a}n density is zero if and only if it has a layered vanishing order.
So \cref{3-graph} can be restated that any $3$-graph $F$ with a layered vanishing order satisfies that $\pi_{\co}(F)=0$.
Recently, Sarkies~\cite{James} extended \cref{3-graph} to $k$-graphs with a special layered vanishing order.
\begin{theorem}[\cite{James}]\label{James-type}
 Let $F$ be a $k$-graph. Then $\pi_{\co}(F)=0$ if  the following hold.
 \begin{enumerate}
     \item[{\rm (a)}] There is a partition $V(F)=V_1\cup V_2$ such that $|e\cap V_2|=1$ for any edge $e\in E(F)$.
     \item[{\rm (b)}] There is an ordering $\sigma$ of $V_1$ such that $L_F(v)$ is vanishing under $\sigma$ for any $v\in V_2$.
 \end{enumerate}
\end{theorem}

Note that (a) says that $F$ is a $(k-1,1)$-partite $k$-graph, which is a special layered $k$-graph with the layered labeling $f$ that $f(v)=i$ for any $v\in V_i$. Then it is easy to see that any ordering $\tau$ respecting $f$ and satisfying that $\tau(v)=\sigma(v)$ for any $v\in V_1$ is a layered vanishing order of $F$.

\subsection{Our results}

Generalizing both \cref{3-graph} and \cref{James-type}, we prove the following theorem.

\begin{theorem}\label{mainthm: type+vanishing}
Let $F$ be a $k$-graph with a layered vanishing order. Then $\pi_{\co}(F)=0$.
\end{theorem}

Our next result provides a necessary condition for a certain family of hypergraphs with vanishing codegree Tur\'an density. A $k$-graph $H$ is \textit{tight} if there is an enumeration $e_1,e_2,\dots,e_m$ of the edges of $H$ such that for every $2\leq i\leq m$, it holds for some $j<i$ that $|e_i\cap e_j|=k-1$.
\begin{theorem}\label{tightconn}
Let $F$ be a tight $k$-graph. If $\pi_{\co}(F)=0$, then $F$ admits a $(k-1,1)$-partition $V_1\cup V_2$ such that $\pi_{\co}(L_F(v))=0$ for every $v\in V_2$.
\end{theorem}

We remark that after we obtained \cref{tightconn}, a stronger result, which states that any $k$-graph $F$ with $\pi_{\co}(F)=0$ has a labeling $f$ satisfies \ref{uniquemax} and \ref{fixmax}, was proved by Yang, Fang and Chen \cite{klayer}.
We include our proof here for the sake of completeness and to keep our paper self-contained.


We end this section with some applications of our results.
\medskip

\noindent \textbf{Linear hypergraphs.} A $k$-graph is \textit{linear} if any pair of its edges have at most one vertex in common. A straightforward application of
 \cref{mainthm: type+vanishing}
 gives the following corollary.

\begin{cor}\label{linear}
Let $F$ be a layered linear $k$-graph. Then $\pi_{\co}(F)=0$.
\end{cor}
\begin{proof}
 Let $F$ be a layered linear $k$-graph equipped with a layered labeling $f$. For any $v\in V(F)$, since $L_F(v)$ is a matching, $L_{F,f}^i(v)$ is vanishing under any ordering of $V(F)$, implying that $\pi_{\co}(F)=0$.
\end{proof}
\medskip

\noindent \textbf{Zycles with an edge removed.} For integers $\ell\geq 2$ and $k\geq3$, the $k$-uniform \emph{zycle} of length $\ell$, denoted by $Z_{\ell}^{(k)}$, is defined as the $k$-graph with
\[
V\left(Z_{\ell}^{(k)}\right)=\{v^j_i :  i\in\mathbb{Z}_\ell, j\in[k-1]\}
\text{~~and~~}
E\left(Z_{\ell}^{(k)}\right)=\{v_i^1 v_i^2\ldots v_i^{k-1} v_{i+1}^j : i\in\mathbb{Z}_\ell,j\in[k-1]\}.
\]
This family of $k$-graphs was introduced by Piga and Sch\"{u}lke \cite{piga2023hypergraphs} and employed by them to prove that zero is an accumulation point of the codegree Tur\'{a}n density when $k\geq3$. Denote by $Z_{\ell}^{(k)-}$ the $k$-graph obtained from $Z_{\ell}^{(k)}$ by removing an edge. Piga and Sch\"{u}lke \cite{piga2023hypergraphs} proved that $\pi_{\co}(Z_{\ell}^{(k)})>0$ and $\pi_{\co}(Z_{\ell}^{(3)-})=0$ for $\ell \geq3$ and asked the following question.

\begin{ques}
 For $k>3$ and sufficiently large $\ell$, what are the minimal subgraphs $F\subseteq Z_{\ell}^{(k)}$
 with $\pi_{\co}(F)>0$?
\end{ques}

\noindent Answering this question, Sarkies \cite{James} proved that $\pi_{\co}(Z_{\ell}^{(k)-})=0$ for $k,\ell\geq 3$. Using \cref{mainthm: type+vanishing}, we can recover this result easily.
\begin{cor}
 For $k,\ell\geq 3$, $\pi_{\co}(Z_{\ell}^{(k)-})=0$.
\end{cor}
\begin{proof}
Suppose that $Z_{\ell}^{(k)-}$ is defined as above with the edge $v_{\ell-1}^1 v_{\ell-1}^2\ldots v_{\ell-1}^{k-1} v_{\ell}^1$ removed. For every $1\leq i\leq \ell$ and $1\leq j\leq k-1$, let $f(v_i^j)=\ell+1$ if $v_i^j=v_{\ell}^1$ and $f(v_i^j)=i$ if $v_i^j\neq v_{\ell}^1$. Then one can easily verify that $f$ is a layered labeling of $Z_{\ell}^{(k)-}$, and that any ordering of $V(Z_{\ell}^{(k)-})$ which respects $f$ is a layered vanishing order of $Z_{\ell}^{(k)-}$, finishing the proof.
\end{proof}
\medskip

\noindent \textbf{Subgraphs of tight cycles.}
For integers $\ell, k$ with $\ell\geq k\geq 3$, the $k$-uniform \textit{tight cycle} of length $\ell$, denoted by $C_{\ell}^{(k)}$, is the $k$-graph with the vertex set
$\left\{v_i : i\in\mathbb{Z}_\ell\right\}$
and the edge set
$\left\{v_iv_{i+1}\ldots v_{i+k-1} : i\in\mathbb{Z}_\ell\right\}$.
Let $C_{\ell}^{(k)-}$ denote the $k$-graph obtained from $C_{\ell}^{(k)}$ by deleting an edge.
Determining the Tur\'{a}n density and the codegree Tur\'{a}n density of $C_{\ell}^{(k)}$ and $C_{\ell}^{(k)-}$ has garnered significant attention, see\cite{3-cycle-turan,4-cycle-turan,minus-luo,MaRong,tightcycle,piga2022codegree,James}.
In particular, Piga, Sales and Sch\"{u}lke  \cite{piga2022codegree} proved that $\pi_{\co}(C_{\ell}^{(3)-})=0$ for $\ell\geq 5$, and Sarkies \cite{James} recently extended this result by proving the following.

\begin{theorem}[\cite{James}]\label{+-1}
 Let $k\geq 3, \ell\geq k+2$ be integers. Then $\pi_{\co}(C_{\ell}^{(k)-})=0$ if and only if $\ell\equiv 0,\pm 1(\mod~k)$.
\end{theorem}

Let $C_{\ell,s}^{(k)-}$ be the $k$-graph obtained from $C_{\ell}^{(k)}$ by deleting $s$ consecutive edges. We further extend \cref{+-1} by proving the following.
\begin{theorem}\label{tightcycle}
Let $\ell>k\geq4$ be integers and $r=\ell(\mod~k)$. Then $\pi_{\co}(C_{\ell,s}^{(k)-})=0$ if and only if $s\geq\min\{r,k-r\}$ if $\ell>3k/2$ and $s\geq k-r$ if $\ell\leq3k/2$.
\end{theorem}
\medskip

\noindent \textbf{Notation.} Given two vertex disjoint hypergraphs $F_1$ and $F_2$, we define $F_1\times F_2$ to be the hypergraph with the vertex set $V(F_1)\cup V(F_2)$ and the edge set $\left\{\{e_1,e_2\}:e_1\in E(F_1),e_2\in E(F_2)\right\}$.
For more than two vertex disjoint hypergraphs $F_1,F_2,\ldots, F_t$, the product of them, denoted by $\prod_{i=1}^t F_i$, is inductively defined by
$$\prod_{i=1}^t F_i=\left(\prod_{i=1}^{t-1} F_i\right)\times F_t.$$

\section{Layered vanishing hypergraphs}

In this section, we prove \cref{mainthm: type+vanishing}, that is, every $k$-graph $F$ with a layered vanishing order satisfies that $\pi_{\co}(F)=0$. Our proof relies on a Ramsey theorem for $\vc$-partite $k$-graphs and an extension of the graph distribution method introduced in \cite{ding20243}.

\subsection{A \textit{v}-partite Ramsey's theorem}
In this subsection, we establish a Ramsey-type theorem for complete \(\boldsymbol v\)-partite \(k\)-graphs, which will play a key role in the proof of \cref{mainthm: type+vanishing}. We begin by recalling two classical versions of Ramsey's theorem.

\begin{theorem}[Ramsey's theorem \cite{ramsey}]\label{ramseythm}
For all $n,k,r\in\mathbb{N}$, there is $N\in\mathbb{N}$ such that any edge coloring of $K_N^{(k)}$ using $r$ colors contains a monochromatic copy of $K_n^{(k)}$.
\end{theorem}

The following partite version of Ramsey's theorem is an immediate consequence of \cref{ramseythm}.

\begin{theorem}\label{partiteramsey}
For all $n,k,r\in\mathbb{N}$ and the positive $k$-vector $\vc$ with all coordinates $1$, there is $N\in\mathbb{N}$ such that any edge coloring of $K_N^{\vc}$ using $r$ colors contains a monochromatic copy of $K_n^{\vc}$.
\end{theorem}

We now extend the above results to complete \(\boldsymbol v\)-partite \(k\)-graphs for arbitrary positive \(k\)-vectors \(\boldsymbol v\).

\begin{theorem}\label{ramsey}
For all $n,k,r\in\mathbb{N}$ and a positive $k$-vector $\vc$, there is an integer $N$ such that any edge coloring of $K^{\boldsymbol{v}}_N$ using $r$ colors contains a monochromatic copy of $K^{\boldsymbol{v}}_n$.
\end{theorem}
\begin{proof}
We prove this theorem by induction on $k$. For $k=2$, since a complete $\boldsymbol{v}$-partite graph is either a complete graph or a complete bipartite graph, this theorem clearly holds by Theorems \ref{ramseythm} and \ref{partiteramsey}.
Now suppose that $k\geq 3$ and our theorem holds for $k-1$. If each coordinate of $\boldsymbol{v}$ is $1$, then our theorem follows as a complete $\boldsymbol{v}$-partite $k$-graph is actually a complete $k$-partite $k$-graph in this case. Therefore, without loss of generality, we may assume that the first coordinate of $\boldsymbol{v}$ is at least $2$. Set $s=|\boldsymbol{v}|, t=r(n-1)+1$
 and choose $N,N_1,\ldots,N_{t}$ satisfying
$$N=N_0\gg N_1\gg N_2\gg\cdots\gg N_{t}=n.$$

Let $\varphi$ be an edge coloring of $K^{\boldsymbol{v}}_{N_0}$ using $r$ colors, and
$V_{1}\cup V_{2}\cup\cdots\cup V_{s}$
be the corresponding $\boldsymbol{v}$-partition.
Next we will find $t$ vertices $v_1,v_2,\ldots,v_{t}$ in $V_{1}$ and for every $1\leq i\leq s$  a sequence of vertex sets $V_i=V_{i}^0\supset V_{i}^1\supset V_{i}^2\supset\cdots\supset V_{i}^t$  satisfying that for all $1\leq j\leq t$
\begin{itemize}
    \item $v_j\in V_{1}^{j-1}\setminus V_{1}^j$,
    \item $|V_{1}^j|=|V_{2}^j|=\cdots=|V_{s}^j|=N_j$, and
    \item $\varphi(e\cup \{v_j\})=\varphi(e'\cup \{v_j\})$ for any two edges $e,e'$ of the $K^{\boldsymbol{v}-\boldsymbol{e}_1}_{N_j}$ on $V_{1}^j\cup V_{2}^j\cup\cdots\cup V_{s}^j$,
\end{itemize}
where $\boldsymbol{e}_1$ is the $1$-vector of length $s$ with the first coordinate $1$.

Let $\ell\geq 1$, and suppose that we have found $\ell-1$ vertices $v_1,v_2,\ldots,v_{\ell-1}$ in $V_{1}$ and for each $1\leq i\leq s$ a sequence of vertex set $V_i=V_{i}^0\supset V_{i}^1\supset V_{i}^2\supset\cdots\supset V_{i}^{\ell-1}$ satisfying the above three statements.
Now let $v_{\ell}\in V_1^{\ell-1}$ be any vertex and construct  $V_{1}^{\ell},V_{2}^{\ell},\ldots,V_{s}^{\ell}$ as follows.
Let $U_{1}^\ell=V_{1}^{\ell-1}\setminus\{v_{\ell}\}$ and $U_{i}^\ell\subseteq V_{i}^{\ell-1}$ be a set of size $N_{\ell-1}-1$ for $2\leq i\leq s$.
Now we define an edge coloring $\varphi_{\ell}$ of the $K^{\boldsymbol{v-e_1}}_{N_{\ell-1}-1}$ on $U_{1}^\ell\cup U_{2}^\ell\cup\cdots\cup U_{k}^\ell$ by setting $\varphi_{\ell}(e)=\varphi(e\cup\{v_{\ell}\})$ for any edge $e\in E(K^{\boldsymbol{v-e_1}}_{N_{\ell-1}-1})$. Then by the induction hypothesis, there is a monochromatic $K^{\boldsymbol{v-e_1}}_{N_{\ell}}$ on $V_{1}^\ell\cup V_{2}^\ell\cup\cdots\cup V_{s}^\ell$, which means that for any two edges $e,e'$ of the $K^{\boldsymbol{v-e_1}}_{N_{\ell}}$, we have $\varphi(e\cup \{v_{\ell}\})=\varphi(e'\cup \{v_{\ell}\})$.

Since $t=r(n-1)+1$, there is a color $c$ and a vertex set  $V=\{v_{i_1},v_{i_2},\ldots,v_{i_n}\}$, with $1\leq i_1<i_2<\cdots<i_n\leq t$, such that $\varphi(e\cup\{v_{i_j}\})=c$ for any $1\leq j\leq n$ and any edge $e$ of the $K^{\boldsymbol{v-e_1}}_{N_{i_j}}$ on $V_{1}^{i_j}\cup V_{2}^{i_j}\cup\cdots\cup V_{s}^{i_j}$, which implies that the $K^{\boldsymbol{v}}_n$ on $V\cup V_{2}^t\cup\cdots\cup V_{s}^t$ is monochromatic.
\end{proof}

\subsection{Embedding vanishing \textit{v}-partite $k$-graphs}

Let $F$ be a $k$-graph with $V(F)=\bigcup_{i=1}^s\{v_i^1,v_i^2,\ldots,v_i^k\}$
and $\sigma$ be an ordering of $V(F)$ such that $\sigma(v_{i_1}^{j_1})<\sigma(v_{i_2}^{j_2})$ if $(i_1,j_1)<(i_2,j_2)$ under the lexicographical order. Then we say that $F$ is a \textit{complete vanishing $k$-graph} if
$$E(F)=\left\{\{v_{i_1}^{1},v_{i_2}^{2},\ldots,v_{i_k}^{k}\} : 1\leq i_1\leq i_2\leq\cdots\leq i_k\leq s\right\}.$$
Further, we use $\mathcal{B}^{(k)}_s$ to denote the complete vanishing $k$-graph on $ks$ vertices.
Note that any vanishing $k$-graph on at most $s$ vertices under a vanishing order of $\mathcal{B}_s^{(k)}$ can be found in $\mathcal{B}_s^{(k)}$.

Let $\boldsymbol{v}=(k_1,k_2,\ldots,k_{|\boldsymbol{v}|})$ be a positive $k$-vector, $F$ be a $\boldsymbol{v}$-partite $k$-graph and $V_1\cup V_2\ldots\cup V_{|\boldsymbol{v}|}$ be a $\boldsymbol{v}$-partition of $V(F)$. Given an ordering $\sigma$ of $V(F)$ which respects the $\boldsymbol{v}$-partition
$V_1\cup V_2\ldots\cup V_{|\boldsymbol{v}|}$
(that is, $\sigma(u)<\sigma(v)$ for any $u\in V_i$ and $v\in V_j$ with $i<j$), we say that $F$ is a \textit{vanishing $\boldsymbol{v}$-partite $k$-graph under $\sigma$} if for every $1\leq i\leq |\boldsymbol{v}|$, the projection $F[V_i]$ is vanishing under $\sigma$. Further, we say that $F$ is a \textit{complete vanishing $\boldsymbol{v}$-partite $k$-graph under $\sigma$} if $F=\prod_{i=1}^{|\vc|}\mathcal{B}_{s_i}^{(k_i)}$
for some positive vector $\boldsymbol{s}=(s_1,s_2,\ldots,s_{|\boldsymbol{v}|})\in\mathbb{Z}^{|\boldsymbol{v}|}$ and with $\mathcal{B}_{s_i}^{(k_i)}$ being the projection of $F$ on $V_i$, and we denote it by $\mathcal{B}_{\boldsymbol{s}}^{\boldsymbol{v}}$.

Next we introduce the $\boldsymbol{v}$-partite $k$-graph distribution. Let $V_1,V_2,\ldots,V_{|\boldsymbol{v}|}$ be $|\boldsymbol{v}|$ finite vertex sets. For each $\boldsymbol{v}$-partite $k$-graph $H$ with the $\boldsymbol{v}$-partition
$V_1\cup V_2\cup \ldots\cup V_{|\boldsymbol{v}|}$, we assign it a non-negative real number $X_H$, which add up to $1$.
So we get a $\boldsymbol{v}$-partite $k$-graph distribution with the $\boldsymbol{v}$-partition
$V_1\cup V_2\cup \ldots\cup V_{|\boldsymbol{v}|}$, denoted by $X_{\boldsymbol{v}}$, by setting ${\rm Pr}(X_{\boldsymbol{v}}=H)=X_H$. Further, if for some $\varepsilon>0$, ${\rm Pr}(e\in X_{\boldsymbol{v}})\geq \varepsilon$ holds for every $\vc$-subset $e$, then we say that $X_{\boldsymbol{v}}$ is \textit{$\varepsilon$-dense}.

\begin{lemma}\label{embedding}
Let $\boldsymbol{v}$ be a positive $k$-vector. For any positive vector $\boldsymbol{s}\in \mathbb{Z}^{|\vc|}$ and real number $\varepsilon>0$, there exist an integer $N$ and a real number $\delta>0$ such that the following hold.
Let $V=\bigcup_{i=1}^{|\vc|}V_i$ be a vertex set with $|V_i|=n\geq N$ for every $1\leq i\leq |\vc|$.
Then for every $\varepsilon$-dense $\vc$-partite $k$-graph distribution $X_{\vc}$ with the $\vc$-partition $\bigcup_{i=1}^{|\vc|}V_i$ and an ordering $\sigma$ of $V$ which respects the $\vc$-partition, there is a $(\sum_{i=1}^{|\vc|}k_is_i)$-subset $U$ of $V$ such that with probability at least $\delta$, $X_{\vc}$ contains the complete vanishing $\vc$-partite $k$-graph $\mathcal{B}_{\s}^{\vc}$ on $U$ under $\sigma$.
\end{lemma}
\begin{proof}
Fix $\varepsilon>0$ and suppose $\vc=(k_1,k_2,\ldots,k_{|\vc|})$, $\s=(s_1,s_2,\ldots,s_{|\vc|})$. We will prove this statement by induction on $\sum_{i=1}^{|\vc|}s_i$. For $\sum_{i=1}^{|\vc|}s_i=|\vc|$, this statement is trivial as $\mathcal{B}_{\s}^{\vc}$ is just a single edge and $X_{\vc}$ is $\varepsilon$-dense.
Now suppose that this statement holds for all positive $(s-1)$-vectors $\s$ with  $s>|\vc|$, and without loss of generality, we may assume that $s_1\geq 2$. In the following, we will show that this statement also holds for all positive $s$-vectors $\s$.

Let $\B^{(k_1)}_{s_1}$ be the projection of $\B^{\vc}_{\s}$ on the first part of the $\vc$-partition, and suppose $V\left(\B^{(k_1)}_{s_1}\right)=\bigcup_{i=1}^{s_1}\{v_i^1,v_i^2,\ldots,v_i^{k_1}\}$. For $0\leq i\leq k_1$, set $\B^{\vc}_{\s,k_1}=\B^{\vc}_{\s}$ and $\B^{\vc}_{\s,i}=\B^{\vc}_{\s,i+1}-v_{s_1}^{k_1-i}$. Note that $\B^{\vc}_{\s,0}=\B^{\vc}_{\s-\boldsymbol{e_1}}$, where $\boldsymbol{e_1}$ is the vector $(1,0,\ldots,0)$ of length $|\vc|.$ We next show that for $0\leq i\leq k_1-1$, if the statement holds for $\B^{\vc}_{\s,i}$, then the statement also holds for $\B^{\vc}_{\s,i+1}$. Therefore, this lemma follows from the induction hypothesis.

For $0\leq i\leq k_1-1$, suppose that the statement holds for $\B^{\vc}_{\s,i}$, $\delta_i$ and $N_i$. Let $X_{\vc}$ be an $\varepsilon$-dense $\vc$-partite $k$-graph distribution with the $\vc$-partition $\bigcup_{i=1}^{|\vc|}V_i$ and each $V_i$ of size $N_{i+1}$ (the value of $N_{i+1}$ will be determined later).
Let $\u=\left(s_1k_1-k_1+i,s_2k_2,\ldots,s_{|\vc|}k_{|\vc|}\right)$, $t=\lceil1/\delta_i\rceil+1$ and
$n_i=\max\{N_i, k_1s_1+it-k_1-t-1\}$.
We construct a red-blue coloring of the auxiliary complete $\u$-partite
$|V(\B^{\vc}_{\s,i})|$-graph $K^{\u}_{N_{i+1}}$ on $\bigcup_{i=1}^{|\vc|}V_i$ as follows.
For every edge $U$ of $K^{\u}_{N_{i+1}}$, if the $\vc$-partite $k$-graph $\B^{\vc}_{\s,i}$ on $U$ appears in $X_{\vc}$ under $\sigma$ with probability at least $\delta_i$, then color the edge $U$ in red, otherwise color it in blue.
By our assumption that the statement holds for $\B^{\vc}_{\s,i}$, $\delta_i$ and $N_i$, there is no blue copy of $K^{\u}_{n_i}$.
Therefore, by \cref{ramsey}, there is a red copy of $K^{\u}_{n_i}$ if $N_{i+1}$ is sufficiently large.
For $1\leq j\leq |\vc|$, choose an arbitrary subset $U_j$ of the $j$-th part of the red $K^{\u}_{n_i}$ such that $|U_1|=k_1s_1+it-k_1-t-1$ and $|U_j|=k_js_j$ if $j\geq 2$.
Suppose that
$$v_1^1,\ldots,v_1^{k_1},\ldots,v_{s_1-2}^1,\ldots,v_{s_1-2}^{k_1},
v_{s_1-1}^1,\ldots,v_{s_1-1}^{k_1-i-1},
u_1^1,\ldots,u_1^{i+1},\ldots,u_t^1,\ldots,u_t^{i+1},
v_{s_1}^{k_1-i+1},\ldots,v_{s_1}^{k_1}$$
are all the vertices from $U_1$ in increasing order from left to right. Then, for each $1\leq \ell\leq t$, the $\vc$-partite $k$-graph $\B^{\vc}_{\s,i}$ on $U_1^{\ell}\cup U_2\cup\cdots\cup U_{|\vc|}$ appears in $X_{\vc}$ with probability at least $\delta_i$, where $$U_1^{\ell}=\left(\bigcup_{j=1}^{s_1-2}\left\{v_j^1,\ldots,v_j^{k_1}\right\}\right)
\bigcup
\left\{v_{s_1-1}^1,\ldots,v_{s_1-1}^{k_1-i-1},
u_{\ell}^1,\ldots,u_{\ell}^{i+1},
v_{s_1}^{k_1-i+1},\ldots,v_{s_1}^{k_1}\right\}.$$
By the choice of $t$, for some $1\leq j<\ell\leq t$, the two $\vc$-partite $k$-graphs $\B^{\vc}_{\s,i}$ on $U_1^{j}\cup U_2\cup\cdots\cup U_{|\vc|}$ and $U_1^{\ell}\cup U_2\cup\cdots\cup U_{|\vc|}$
appear simultaneously in $X_{\vc}$ with probability at least $\delta_{i+1}:=\delta_i/\binom{t}{2}$, which implies that the $\vc$-partite $k$-graph $\B^{\vc}_{\s,i+1}$ on $\left(U_1^{j}\cup\{u_\ell^1\}\right)\cup U_2\cup\cdots\cup U_{|\vc|}$ appears in $X_{\vc}$ with probability at least $\delta_{i+1}$, finishing the proof.
\end{proof}

\begin{lemma}\label{embed}
Let $\vc$ be a positive $k$-vector. For any positive vector $\boldsymbol{s}\in \mathbb{Z}^{|\vc|}$ and real number $\varepsilon>0$, there exist an integer $N$ and a real number $\delta>0$ such that the following hold.
Let $V=\bigcup_{i=1}^{|\vc|}V_i$ be a vertex set with $|V_i|=n\geq N$ for every $1\leq i\leq |\vc|$.
Then for every $\varepsilon$-dense $\vc$-partite $k$-graph distribution $X_{\vc}$ with the $\vc$-partition $\bigcup_{i=1}^{|\vc|}V_i$ and an ordering $\sigma$ of $V$ which respects the $\vc$-partition, there are $U_1\subseteq V_1,\ldots,U_{|\vc|}\subseteq V_{|\vc|}$ with $(|U_1|,\ldots,|U_{|\vc|}|)=\s$ such that
every vanishing $\vc$-partite $k$-graph on $\bigcup_{i=1}^{|\vc|} U_i$ under $\sigma$ appears in
$X_{\vc}$ with probability at least $\delta$.
\end{lemma}
\begin{proof}
Let $N'$ and $\delta$ be given by \cref{embedding} with $\s$ and $\varepsilon$ applied. Suppose $\s=(s_1,s_2,\ldots,s_{|\vc|})$ and on the contrary that for every $1\leq i\leq |\vc|$ and every $s_i$-subset $U_i$ of $V_i$, there is a $\vc$-partite $k$-graph $F$ on $\bigcup_{i=1}^{|\vc|} U_i$ which is vanishing  under $\sigma$ but appears in $X_{\vc}$ with probability less than $\delta$. Then we get an edge colored complete $\s$-partite $(\sum_{i=1}^{|\vc|}s_i)$-graph on $\bigcup_{i=1}^{|\vc|}V_i$ by coloring $\bigcup_{i=1}^{|\vc|} U_i$ with $F$.

Since the number of vanishing $k$-graphs on $\sum_{i=1}^{|\vc|}s_i$ vertices is bounded, by \cref{ramsey}, if $N$ is large enough, then there is a complete $\s$-partite $(\sum_{i=1}^{|\vc|}s_i)$-graph $K^{\s}_{N'}$ with all edges receiving the same label $F$. By the choice of $N'$, there exists a $(\sum_{i=1}^{|\vc|}k_is_i)$-subset of $V(K^{\s}_{N'})$ such that the complete vanishing $\vc$-partite $k$-graph $\mathcal{B}_{\s}^{\vc}$ on this subset under $\sigma$ appears in $X_{\vc}$ with probability at least $\delta$. Since $\mathcal{B}_{\s}^{\vc}$ contains all the vanishing $\vc$-partite $k$-graphs with the $i$-th part of size $s_i$, there is an edge $U$ in the complete $\s$-partite $(\sum_{i=1}^{|\vc|}s_i)$-graph $K^{\s}_{N'}$ for which $F$ appears with probability at least $\delta$, contradicting that this edge is colored with $F$.
\end{proof}

\subsection{Proof of \cref{mainthm: type+vanishing}}

\begin{lemma}\label{embed1}
Let $\vc\in \mathbb{Z}^t$ be a positive $k$-vector with the $t$-th coordinate being $1$. Let $F$ be a $\vc$-partite $k$-graph with the $\vc$-partition $\bigcup_{i=1}^{t}V_i$ and with a layered vanishing order respecting $f_{\vc}$, where $f_{\vc}$ is the layered function of $F$ such that for any $w\in V(F)$, $f_{\vc}(w)=i$ if $w\in V_i$. Then for any $\varepsilon>0$, there are integers $m$ and $n$ such that the following hold. Let $H$ be an $n$-vertex $\vc$-partite $k$-graph and $\bigcup_{i=1}^t X_i$ be the corresponding $\vc$-partition with $|X_i|\geq m$ for every $1\leq i\leq t$. If $d_H(S)\geq\varepsilon n$ for every $(\vc-\boldsymbol{e}_t)$-subset $S$ of $V(H)$, then there is an embedding of $F$ into $H$ with every vertex $v\in V_i$ embedded into $X_i$.
\end{lemma}
\begin{proof}
Let $\sigma$ be a layered vanishing order of $F$ respecting $f_{\vc}$. Then for any $v\in V_t$, the link graph $L_F(v)$ of $v$ is a $(\vc-\boldsymbol{e}_t)$-partite $(k-1)$-graph on $\bigcup_{i=1}^{t-1}V_i$ which is vanishing under $\sigma$. Now take an arbitrary layered ordering $\tau$ of $H$ and consider the $(\vc-\boldsymbol{e}_t)$-partite $(k-1)$-graph distribution $X_{\vc-\boldsymbol{e}_t}$ on $\bigcup_{i=1}^{t-1}X_i$, which is obtained by randomly choosing a vertex $v\in X_t$ and setting $X_{\vc-\boldsymbol{e}_t}=L_H(v)$. Since $d_H(S)\geq\varepsilon n$ for every $(\vc-\boldsymbol{e}_t)$-subset $S$ of $V(H)$, we conclude that $X_{\vc-\boldsymbol{e}_t}$ is $\varepsilon$-dense. Therefore, by \cref{embed}, there is an $\boldsymbol{\alpha}$-subset $A$ of $\bigcup_{i=1}^{t-1}X_i$ such that every vanishing $(\vc-\boldsymbol{e}_t)$-partite $(k-1)$-graph on $A$ appears in $X_{\vc-\boldsymbol{e}_t}$ with probability at least $\delta$, where $\boldsymbol{\alpha}=(|V_1|,|V_2|,\ldots,|V_{t-1}|)$. This actually implies a copy of $F$ in $H$ as desired.
\end{proof}

\begin{proof}[Proof of \cref{mainthm: type+vanishing}]

Let $F$ be a $k$-graph with a layered vanishing order $\sigma$ and let $f$ be the corresponding layered function. We next prove that $\pi_{\co}(F)=0$ by induction on the number of layers $r:=|\{f(v):v\in V(F)\}|$.
For $r=1$, $\pi_{\co}(F)=0$ holds trivially as the $k$-graph $F$ contains no edge.
Now suppose that $r\geq 2$ and our statement holds for $r-1$, that is, $\pi_{\co}(F')=0$ for all $k$-graphs $F'$ with a layered vanishing order of $r-1$ layers.
Given $\varepsilon>0$, we choose
$$1/n\ll 1/m\ll \varepsilon,1/|V(F)|.$$
Let $H$ be an $n$-vertex $k$-graph with $\delta_{\co}(H)\geq\varepsilon n$. We next show that $H$ contains a copy of $F$.

For $1\leq i\leq r$, denote by $\mathcal{L}_i$ the $i$-th layer of $F$, that is, $\mathcal{L}_i=\{v\in V(F): f(v)=i\}$.
Set $\widetilde{F}=F-\mathcal{L}_r$. Then one can easily see that $f|_{V(\widetilde{F})}$ is a layered function of $\widetilde{F}$ with $r-1$ layers and $\sigma|_{V(\widetilde{F})}$ is a layered vanishing order of $\widetilde{F}$ with $f|_{V(\widetilde{F})}$, which by our induction hypothesis implies that $\pi_{\co}(\widetilde{F})=0$. Denote by $F_r$ the $k$-graph induced by the edge set $\{e\in E(F):e\cap\mathcal{L}_r\neq\emptyset\}$. If $F_r$ contains no edge, then $\pi_{\co}(F)=\pi_{\co}(\widetilde{F})=0$. So we assume that $F_r$ contains at least one edge, and then \ref{uniquemax} implies that $|e\cap \mathcal{L}_r|=1$ for every $e\in E(F_r)$. Further, by \ref{fixmax}, we know that for some positive $k$-vector $\vc\in\mathbb{Z}^t$ with the $t$-th coordinate being $1$ and some $t$ integers $1\leq i_1<i_2<\ldots<i_t=r$, the $k$-graph $F_r$ is actually $\vc$-partite on $\bigcup_{j=1}^t \mathcal{L}_{i_j}$.

Next we will glue a number of copies of $\widetilde{F}$ to get a large $k$-graph $\mathcal{F}$ with a layered vanishing order of $r-1$ layers. For $1\leq j\leq t-1$, let
$X_j=\left\{(j-1)m+1,(j-1)m+2,\ldots,jm\right\}$
and
$\mathcal{L}_{i_j}=\{v_{j,1},v_{j,2},\ldots,v_{j,\ell_j}\}$ with $\sigma(v_{j,1})<\sigma(v_{j,2})<\ldots<\sigma(v_{j,\ell_j})$.
Denote by $\mathcal{S}$ the family of all $\s$-subsets of $\bigcup_{j=1}^{t-1}X_j$ with
$\s=(\ell_1,\ell_2,\ldots,\ell_{t-1})$.
Given $S\in \mathcal{S}$ with
$S\cap X_j=\{s_{j,1},s_{j,2},\ldots,s_{j,\ell_j}\}$ for $1\leq j\leq t-1$, let $F_S$ be a copy of $\widetilde{F}$ on $\bigcup_{i=1}^{r-1}V_{i,S}$
such that
\begin{itemize}
    \item $V_{j,S}$ is a copy of $\mathcal{L}_j$ for $j\notin\{i_1,i_2,\ldots,i_{t-1}\}$, and
    \item $V_{i_j,S}=S\cap X_j$ and $s_{j,i}$ is a copy of $v_{j,i}$ for $1\leq j\leq t-1$ and $1\leq i\leq \ell_j$.
\end{itemize}
Finally, the $k$-graph $\mathcal{F}$ is defined to be the union of all such $F_S$'s, that is, $V(\mathcal{F})=\bigcup_{S\in \mathcal{S}}V(F_S)$ and $E(\mathcal{F})=\bigcup_{S\in \mathcal{S}}E(F_S)$.

Next we show that $\mathcal{F}$ has a layered vanishing order of $r-1$ layers. Firstly, note that for each $u\in V(\mathcal{F})$ and $v\in V(\widetilde{F})$, by letting $g(u)=f(v)$ if $u$ is a copy of $v$, we get a layered function $g$ of $\mathcal{F}$ with $r-1$ layers. Now let $\tau$ be a layered ordering of $\mathcal{F}$ with $g$ satisfying that
\begin{itemize}
    \item for $u,v\in V_{j,S}$ with $j\notin\{i_1,i_2,\ldots,i_{t-1}\}$, $\tau(u)<\tau(v)$ if $\sigma(u')<\sigma(v')$ and $u,v$ are respectively copies of $u',v'$, and
    \item $\tau(x)<\tau(y)$ if $x<y$ for any $x,y\in \bigcup_{j=1}^{t-1}X_j$.
\end{itemize}
We claim that $\tau$ is a layered vanishing order of $\mathcal{F}$. Actually, by \ref{addtional}, $L_{\mathcal{F}}^i(v)$ is a vertex disjoint union of $L_{F_S}^i(v)$ for several elements $S\in \mathcal{S}$ if $v\in\bigcup_{j=1}^{t-1}X_j$, and is $L_{F_S}^i(v)$ for some element $S\in \mathcal{S}$ if $v\notin\bigcup_{j=1}^{t-1}X_j$. So by the definition of $\tau$ and $\sigma$, $L_{\mathcal{F}}^i(v)$ is vanishing under $\tau$.

By the induction hypothesis, there is a copy of $\mathcal{F}$ in $H$. Setting $X_t=V(H)\setminus V(\mathcal{F})$ and applying \cref{embed1}, we get an $S\in\mathcal{S}$ and a subset $V\subseteq X_t$ which spans a copy of $F_r$ under $\tau$ with $\mathcal{L}_{i_j}$ embedded into $X_j$ for $1\leq j\leq t$. Therefore, the copy of $F_r$ together with the copy of $F_S$ give us a copy of $F$, finishing the proof.
\end{proof}

\section{Tight hypergraphs}
In this section, we consider tight hypergraphs with zero codegree Tur\'an density. Theorems \ref{tightconn} and \ref{tightcycle} will be proved in the following two subsections.

\subsection{Vector designs: Proof of \cref{tightconn}}

A set $\mathcal{V}$ of $k$-vectors of length $r$ is a \textit{$(k,r)$-vector-design} if for every $(k-1)$-vector $\boldsymbol{\alpha}\in\mathbb{Z}^r$ there is exactly one unit vector $\boldsymbol{e}\in\mathbb{Z}^{r}$ with $\boldsymbol{\alpha}+\boldsymbol{e}\in \mathcal{V}$.
Let $r,m$ be two integers, and
$\boldsymbol{\alpha}=(a_1,\dots,a_r), \boldsymbol{\beta}=(b_1,\dots,b_{rm})$ be two $k$-vectors.  We say that $\boldsymbol{\beta}$ is an \textit{$m$-partition} of $\boldsymbol{\alpha}$ if
$\sum_{j=(i-1)m+1}^{im} b_j=a_i$ for all $1\leq i\leq r$,
and denote by
$\mathcal{P}_{\boldsymbol{\alpha}}(m)$ the collection of all $m$-partitions of $\boldsymbol{\alpha}$.
Further, we say that $\boldsymbol{\beta}$ is a \textit{strict $m$-partition} of $\boldsymbol{\alpha}$ if $\max\{b_j : (i-1)m+1\leq j\leq im\}<a_i$ for some $1\leq i\leq r$.

\begin{lemma}\label{refine}
Let $k,r$ be positive integers, and $\mathcal{V}$ be a $(k,r)$-vector-design. Then there is an integer $m$ and a $(k,rm)$-vector-design $\mathcal{U}\subseteq\cup_{\boldsymbol{\alpha}\in\mathcal{V}}\mathcal{P}_{\boldsymbol{\alpha}}(m)$ such that if $\boldsymbol{\alpha}\in\mathcal{V}$ is not a $(k-1,1)$-vector, then every $\boldsymbol{\beta}\in\mathcal{U}\cap\mathcal{P}_{\boldsymbol{\alpha}}(m)$ is a strict partition of $\boldsymbol{\alpha}$.
\end{lemma}

\begin{proof}
Let $m$ be the minimum positive integer that is divided by the product of all positive coordinates for every $k$-vector in $\mathcal{V}$.
For every $\boldsymbol{\alpha}=(a_1,a_2,\dots,a_r)\in\mathcal{V}$ and $1\leq i\leq r$,
let $f_{\boldsymbol{\alpha},i}:\mathbb{Z}/m\mathbb{Z}\rightarrow \mathbb{Z}/m\mathbb{Z}$ be a bijection satisfying that
\begin{itemize}
    \item $f_{\boldsymbol{\alpha},i}(0)=0$;
    \item If $a_i\neq 0$, then $f_{\boldsymbol{\alpha},i}(ca_i)=cp_{\boldsymbol{\alpha}}$ for any $c\in[m/a_i-1]$, where $p_{\boldsymbol{\alpha}}:=\min\{a_i>0 : 1\leq i\leq r\}$.
\end{itemize}
Note that $f_{\boldsymbol{\alpha},i}$ exists as $\prod_{a_i\neq0} a_i$ divides $m$.
For any $\boldsymbol{\alpha}\in\mathcal{V}$, let
$$\mathcal{U}_{\boldsymbol{\alpha}}
=\left\{(b_1,b_2,\dots,b_{rm})\in\mathcal{P}_{\boldsymbol{\alpha}}(m) : \sum_{i=1}^{r} f_{\boldsymbol{\alpha},i}\left(\sum_{j=(i-1)m+1}^{im}jb_j\right)=1\right\}.$$
Note that for any $(k-1)$-vector $\boldsymbol{x}\in\mathbb{Z}^{rm}$ there exists at most one $\boldsymbol{\beta}\in\mathcal{U}_{\boldsymbol{\alpha}}$ such that $\boldsymbol{\beta}-\boldsymbol{x}$ is a unit vector.
Finally, the set $\mathcal{U}$ is defined to be $\cup_{\boldsymbol{\alpha}\in\mathcal{V}}\mathcal{U}_{\boldsymbol{\alpha}}$.

We first show that $\mathcal{U}$ is a $(k,rm)$-vector-design.
Let $\boldsymbol{x}\in\mathbb{Z}^{rm}$ and $\boldsymbol{y}\in\mathbb{Z}^r$ be two $(k-1)$-vectors with $\boldsymbol{x}\in\mathcal{P}_{\boldsymbol{y}}(m)$.
On one hand, since $\mathcal{V}$ is a $(k,r)$-vector-design, there exists a $k$-vector $\boldsymbol{\alpha}\in\mathcal{V}$ such that $\boldsymbol{\alpha}-\boldsymbol{y}$ is a unit vector.
Then by the definition of $\mathcal{U}_{\boldsymbol{\alpha}}$, there is a unique $k$-vector $\boldsymbol{\beta}\in\mathcal{U}_{\boldsymbol{\alpha}}$ such that $\boldsymbol{\beta}-\boldsymbol{x}$ is a unit vector.
On the other hand, suppose that there are two $k$-vectors $\boldsymbol{\beta}_1\in\mathcal{U}_{\boldsymbol{\alpha}_1},\boldsymbol{\beta}_2\in\mathcal{U}_{\boldsymbol{\alpha}_2}$ such that both
$\boldsymbol{\beta}_1-\boldsymbol{x}$ and $\boldsymbol{\beta}_2-\boldsymbol{x}$ are unit vectors.
Then it follows that $\boldsymbol{\alpha}_1-\boldsymbol{y}$ and $\boldsymbol{\alpha}_2-\boldsymbol{y}$ are also unit vectors.
Since $\mathcal{V}$ is a $(k,r)$-vector-design, we conclude that $\boldsymbol{\alpha}_1=\boldsymbol{\alpha}_2$.
Hence, $\boldsymbol{\beta}_1=\boldsymbol{\beta}_2$ follows from the definition of $\mathcal{U}_{\boldsymbol{\alpha}_1}$.

We next show that for any $\boldsymbol{\alpha}\in\mathcal{V}$ that is not a $(k-1,1)$-vector (i.e., $p_{\boldsymbol{\alpha}}\geq2$), every $\boldsymbol{\beta}\in\mathcal{U}_{\boldsymbol{\alpha}}$ is a strict partition of $\boldsymbol{\alpha}$.
Suppose on the contrary that there is a $\boldsymbol{\beta}=(b_1,b_2,\dots,b_{rm})\in\mathcal{U}_{\boldsymbol{\alpha}}$ which is not a strict partition of $\boldsymbol{\alpha}$,
then for every $1\leq i\leq r$ and $(i-1)m+1\leq j\leq im$, either $b_j=0$ or $b_j$ equals to the $i$-th coordinate of $\boldsymbol{\alpha}$. Thus, $\sum_{j=(i-1)m+1}^{im}jb_j$ is a multiple of the $i$-th coordinate of $\boldsymbol{\alpha}$.
Then it follows from the definition of $f_{\boldsymbol{\alpha},i}$ that  $f_{\boldsymbol{\alpha},i}\left(\sum_{j=(i-1)m+1}^{im}jb_j\right)$ is divided by $p_{\boldsymbol{\alpha}}$, which contradicts that
$\sum_{i=1}^s f_{\boldsymbol{\alpha},i}\left(\sum_{j=(i-1)m+1}^{im}jb_j\right)=1$ as $p_{\boldsymbol{\alpha}}\geq 2$.
 \end{proof}

\cref{refine} gives the following corollary, which is crucial for the proof of \cref{tightconn}.

 \begin{cor}\label{design}
For any positive integer $k$, there is a $(k,r)$-vector-design consisting of $(k-1,1)$-vectors for some integer $r$.
\end{cor}
\begin{proof}
The $(k,1)$-vector-design clearly exists. Then applying \cref{refine} at most $k$ times gives us a $(k,r)$-vector-design consisting of $(k-1,1)$-vectors for some integer $r$.
\end{proof}

We still need the following result, which follows from the suspension theorem in \cite{DingLiuYang}.
\begin{theorem}[\cite{DingLiuYang}]\label{suspension}
Let $k\geq 3$ be an integer and $F$ be a $k$-graph.
If $\pi_{\co}(F)=0$, then $\pi_\co(L_F(v))=0$ for every $v\in V(F)$.
\end{theorem}

Given a $k$-graph $H$ and a partition $\mathcal{P}=\cup_{i=1}^r V_i$ of $V(H)$, let $\boldsymbol{\mathrm{i}}_{\mathcal{P}}(H)=\{\boldsymbol{\mathrm{i}}_{\mathcal{P}}(e) : e\in E(H)\}$.
For every $\vc\in \boldsymbol{\mathrm{i}}_{\mathcal{P}}(H)$, we denote by $H_{\vc}$ the subhypergraph of $H$ whose edge set consists of all edges with index vector $\vc$. We now give the proof of \cref{tightconn}.


\begin{proof}[Proof of \cref{tightconn}]
Let $k\geq 3$ be an integer. By \cref{design}, there is a $(k,r)$-vector-design $\mathcal{V}$ consisting of $(k-1,1)$-vectors for some integer $r$. Let $m\geq k$ be an integer and $n=mr$. Now let $H$ be an $n$-vertex $k$-graph with a partition $\mathcal{P}=\cup_{i=1}^r V_i$ of $V(H)$ satisfying the following conditions.
\begin{itemize}
    \item $\boldsymbol{\mathrm{i}}_{\mathcal{P}}(H)=\mathcal{V}$;
    \item $|V_1|=|V_2|=\dots=|V_r|=m$;
    \item $H_{\vc}$ is a complete $\vc$-partite $k$-graph for every $\vc\in \boldsymbol{\mathrm{i}}_{\mathcal{P}}(H)$.
\end{itemize}
Since $\boldsymbol{\mathrm{i}}_{\mathcal{P}}(H)=\mathcal{V}$ is a vector design, we conclude that $\delta_{\co}(H)\geq m-1=n/r-1$ and any two edges intersecting on $k-1$ vertices have the same index vector.
Recall that every vector in $\mathcal{V}$ is a $(k-1,1)$-vector. Hence, the latter conclusion implies that every tight subhypergraph of $H$ is $(k-1,1)$-partite. Choosing $m$ sufficiently large, we conclude that every tight $k$-graph $F$ with $\pi_{\co}(F)=0$ must be $(k-1,1)$-partite. Combining this with \cref{suspension} completes the proof.
\end{proof}

\subsection{Subgraphs of tight cycles: Proof of \cref{tightcycle}}\label{proof-cycle}
In the following, we always perform modulo operation if necessary, and use $[\ell]$ to denote the vertex set of $C_{\ell}^{(k)}$ and use $e_i~ (i \in [\ell])$ to denote the edge
$\{i,i+1,\ldots,i+k-1\}$ of $C_{\ell}^{(k)}$.

\subsubsection{The auxiliary graph $\Gamma_F$}

Given a $k$-graph $F$, we define $\Gamma_F$ to be the graph on $V(F)$ such that for any two vertices $u,v\in V(F)$, $uv$ is an edge of $\Gamma_F$ if and only if $L_F(u)\cap L_F(v)\neq \emptyset$. Clearly, if $F'$ is a subgraph of $F$, then $\Gamma_{F'}$ is also a subgraph of $\Gamma_F$.
The $k$-uniform tight path of length $\ell$, denoted by $P_{\ell}^{(k)}$, is the $k$-graph on $\ell$ vertices such that there is an enumeration of vertices such that any $k$ consecutive vertices form an edge.
When $F$ is a tight cycle or a tight path, we have the following easy observation for $\Gamma_F$.
\begin{observation}
For integers $\ell>k$ and $d=\gcd(\ell,k)$, $\Gamma_{C_{\ell}^{(k)}}$ is the disjoint union of $d$ cycles of length $\ell/d$ and $\Gamma_{P_{\ell}^{(k)}}$ is the disjoint union of $k$ paths. Moreover, $i,j\in [\ell] $ are contained in the same cycle of $\Gamma_{C_{\ell}^{(k)}}$ if and only if $i=j(\mod~d)$.
\end{observation}

The next lemma provides a sufficient condition for the existence of an ordering such that each of a family of tight paths from a tight cycle is vanishing under this ordering.

\begin{lemma}\label{path}
Let $F_1,F_2,\ldots,F_s$ be $s$ tight paths from a tight cycle $C_{\ell}^{(k)}$. If $G=\bigcup_{i=1}^s\Gamma_{F_i}$ contains no cycle, then there is an ordering $\sigma$ of $[\ell]$ such that for any $1\leq i\leq s$, $F_i$ is vanishing under $\sigma$.
\end{lemma}
\begin{proof}
 Recall that $\Gamma_{C_{\ell}^{(k)}}$ is a disjoint union of cycles and $\Gamma_{F_i}$ is a subgraph of $\Gamma_{C_{\ell}^{(k)}}$ for each $1\leq i\leq s$. Therefore, $G$ is a disjoint union of paths as it contains no cycle. Now we give an arbitrary orientation of each edge of $G$ such that the resulting oriented graph is a disjoint union of directed paths, and denote these directed paths by $\vec{P}_1,\vec{P}_2,\ldots,\vec{P}_m$. Let $\sigma$ be an ordering of $[\ell]$ satisfying that
 \begin{itemize}
     \item $\sigma(a)<\sigma(b)$ if $(a,b)$ is an arc of $\vec{P}_i$ for some $i\in[m]$, and
     \item $\sigma(a)<\sigma(b)$ if $a\in V(\vec{P}_i)$ and $b\in V(\vec{P}_j)$ with $1\leq i<j\leq m$.
 \end{itemize}
 For any $1\leq i\leq s$, since $\Gamma_{F_i}$ is a disjoint union of $k$ paths, one can easily verify that $F_i$ is vanishing under $\sigma$.
\end{proof}

\subsubsection{Proof of \cref{tightcycle}}

We need the following two lemmas for the proof of \cref{tightcycle}.
\begin{lemma}\label{suff1}
Let $\ell>k\geq3$ be integers.
If $F\subseteq C_{\ell}^{(k)}$ admits a $(k-1,1)$-partition $V_1\cup V_2$ with $|V_2|\geq 2$, then $\pi_{\co}(F)=0$.
\end{lemma}
\begin{proof}
 Let $F$ be a $(k-1,1)$-partite subgraph of $C_{\ell}^{(k)}$ with a $(k-1,1)$-partition $V_1\cup V_2$ such that $|V_2|\geq 2$ and $|e\cap V_2|=1$ for each edge $e\in E(F)$.
 Without loss of generality, we may assume that $V_2=\{i_1,i_2,\ldots,i_s\}$ with $1\leq i_1< i_2<\ldots< i_s=\ell$, and $F$ is the maximal $(k-1,1)$-partite subgraph of $C_{\ell}^{(k)}$ with the $(k-1,1)$-partition $V_1\cup V_2$.
 That is, $F$ is obtained from $C_{\ell}^{(k)}$ by deleting the edges either containing $\{i_j,i_{j+1}\}$ for some $j\in[s]$  or containing no element in $V_2$.
 Set $r_1=i_1-1$ and $r_j=i_j-i_{j-1}-1$ for $2\leq j\leq s$.
 Therefore, for any $j\in[s]$, the edges $e_{i_j-k+1},\ldots,e_{i_{j-1}}$ are deleted if $r_j\leq k-1$ and the edges $e_{i_{j-1}+1},\ldots,e_{i_j-k}$ are deleted if $r_j\geq k$.
 Further, we may assume that $r_j+r_{j+1}\geq k-1$ for any $j\in[s]$, as otherwise $F$ is a subgraph of the maximal $(k-1,1)$-partite subgraph of $C_{\ell}^{(k)}$ with the $(k-1,1)$-partition $(V_1\cup\{i_j\})\cup (V_2\setminus\{i_j\})$.

For the sake of convenience, we use a string, say $a_1a_2\ldots a_m$, to denote the $(k-1)$-graph with the vertex set
$\{a_i : i\in[m]\}$
and the edge set
$\{a_ia_{i+1}\ldots a_{i+k-2} : 1\leq i\leq m-k+2\}$.
For example, for $m\geq k-1$, the string $12\ldots m12\ldots (k-2)$ represents the $(k-1)$-uniform tight cycle $C_{m}^{(k-1)}$.
For each $j\in[s]$, setting
$\mathcal{Q}_j^+=(i_j+1)(i_j+2)\ldots(i_j+k-1),
\mathcal{Q}_j^-=(i_j-k+1)(i_j-k+2)\ldots(i_j-1)$ and $\mathcal{P}_j=(i_j+1) (i_j+2)\ldots(i_{j+1}-1)$,
it is not hard to see that
 \[
L_F(i_j)= \left\{
\begin{aligned}
&\mathcal{P}_{j-1}\mathcal{P}_{j}, &\text{if} \ r_j,r_{j+1}\leq k-1,\\
&\mathcal{P}_{j-1}\mathcal{Q}^+_{j}, &\text{if} \ r_j\leq k-1 < r_{j+1},\\
&\mathcal\mathcal{Q}^-_{j}\mathcal{P}_{j}, &\text{if} \ r_{j+1}\leq k-1<r_j,\\
&\mathcal{Q}^-_{j}\mathcal{Q}^+_{j}, &\text{if} \ r_j,r_{j+1}> k-1.
\end{aligned}
\right.
\]
Note that each $L_F(i_j)~ (1\leq j\leq s)$ is a subgraph of the $(k-1)$-uniform tight cycle $\mathcal{P}_1\mathcal{P}_2\ldots\mathcal{P}_s\mathcal{P}'$ of length $\ell'$,
where $\ell'=\sum_{j=1}^{s}r_j$ and $\mathcal{P'}$ is the sub-string of $\mathcal{P}_1\mathcal{P}_2\ldots\mathcal{P}_s$ on the first $k-2$ elements.
Since the order of $L_F(i_j)$ is at most $r_j+r_{j+1}$ and $s\geq 2$, we know that each $L_F(i_j)$ is a $(k-1)$-uniform tight path.
Then by \cref{mainthm: type+vanishing} and \cref{path}, to prove that $\pi_{\co}(F)=0$, we only need to show that $\bigcup_{i=1}^{s}\Gamma_{L_{F}(i_j)}$ contains no cycle.

Given two strings $\mathcal{S}=a_1a_2\ldots a_m$ and $\mathcal{S'}=b_1b_2\ldots b_n$, we define $\mathcal{S}\cap \mathcal{S'}$ to be the
sub-string $c_1c_2\ldots c_q$ of both $\mathcal{S}$ and $\mathcal{S'}$ with $c_1=b_1$ and $c_q=a_m$.
For any $j\in[s]$, by the formulation of $L_F(i_j)$, we know that
\[
L_F(i_{j-1})\cap L_F(i_{j})= \left\{
\begin{aligned}
&\mathcal{P}_{j-1}, &\text{if} \ r_j\leq k-1,\\
&\mathcal{Q}_{j-1}^+\cap\mathcal{Q}_{j}^-, &\text{if} \ r_j> k-1.
\end{aligned}
\right.
\]
If $L_F(i_{j-1})\cap L_F(i_{j})=\emptyset$ for some $j\in[s]$, then one can easily verify that $\bigcup_{i=1}^s L_F(i_j)$ is a subgraph of a tight path, which implies that $F$ is a $k$-partite $k$-graph, and therefore $\pi_{\co}(F)=0$. So we may assume that $L_F(i_{j-1})\cap L_F(i_{j})\neq\emptyset$ for any $j\in[s]$.

Without loss of generality, we may assume that $\mathcal{P}_1\mathcal{P}_2\ldots\mathcal{P}_s=12\ldots\ell'$. Then $\bigcup_{i=1}^{s}\Gamma_{L_{F}(i_j)}$ is a subgraph of $\Gamma_{C_{\ell'}^{(k-1)}}$. Recall that $\Gamma_{C_{\ell'}^{(k-1)}}$ is the disjoint union of $d$ cycles such that $i$ and $j$ are contained in the same cycle if $i=j(\mod~d)$, where $d=\gcd(\ell',k-1)$. Next we show that in each of these $d$ cycles, there is an edge which is missed in $\bigcup_{i=1}^{s}\Gamma_{L_{F}(i_j)}$, and therefore $\bigcup_{i=1}^{s}\Gamma_{L_{F}(i_j)}$ contains no cycle as desired.

For any $j\in[s]$, let $x_j$ be the last element in the string $L_F(i_j)$, and let
 \[
 \mathcal{S}_{j-1}=
 \left\{
\begin{aligned}
&(x_{j-1}-k+2)(x_{j-1}-k+3)\ldots(x_{j-1}-r_j), &\text{if} \ r_j\leq k-1,\\
&(x_{j-1}-k+2)(x_{j-1}-k+3)\ldots(x_{j-1}+r_j-2k+2), &\text{if} \ \ r_j>k-1.
\end{aligned}
\right.
\]
Then the length of $\mathcal{S}_{j-1}$ is $|k-1-r_j|$, and $\mathcal{S}_{j-1}, \mathcal{S}_j$ satisfy the following.
\begin{itemize}
    \item If $r_j,r_{j+1}\leq k-1$, then
    $x_j=x_{j-1}+r_j$,
    implying that
    $\mathcal{S}_j=(x_{j-1}+r_j-k+2)\ldots (x_{j-1})$. Therefore, $\mathcal{S}_j\mathcal{S}_{j-1}$ is a string of consecutive numbers taken modulo $d$.
    \item If $r_j\leq k-1<r_{j+1}$, then
    $x_j=x_{j-1}+k-1$,
    implying that
    $\mathcal{S}_j=(x_{j-1}+1)\ldots (x_{j-1}+r_{j+1}-k+1)$.
    Therefore, $\mathcal{S}_j$ and $\mathcal{S}_{j-1}$ have the same first element taken modulo $d$.
    \item If $r_j> k-1\geq r_{j+1}$, then
    $x_j=x_{j-1}+r_j+r_{j+1}-k+1$,
    implying that
    $\mathcal{S}_j=(x_{j-1}+r_j+r_{j+1}-2k+3)\ldots (x_{j-1}+r_{j}-k+1)$.
    Therefore, $\mathcal{S}_j$ and $\mathcal{S}_{j-1}$ have the same last element taken modulo $d$.
    \item If $r_j,r_{j+1}> k-1$, then
    $x_j=x_{j-1}+r_j$,
    implying that
    $\mathcal{S}_j=(x_{j-1}+r_j-k+2)\ldots (x_{j-1}+r_j+r_{j+1}-2k+2)$.
    Therefore, $\mathcal{S}_{j-1}\mathcal{S}_j$ is a string of consecutive numbers taken modulo $d$.

\end{itemize}
Since the length of $L_F(i_{j-1})\cap L_F(i_{j})$ is $r_j$ if $r_j\leq k-1$ and is $2(k-1)-r_j$ if $r_j> k-1$, we know that for any $x\in \mathcal{S}_j~(j\in[s])$, the pair
$x$ and $x+k-1$ do not form an edge of $\bigcup_{i=1}^{s}\Gamma_{L_{F}(i_j)}$ (while they form an edge of $\Gamma_{C_{\ell'}^{(k-1)}}$).
Therefore, to achieve our goal, it suffices to show that there exist $d$ integers from strings $\mathcal{S}_1,\mathcal{S}_2,\ldots,\mathcal{S}_s$ which are pairwise distinct when taken modulo $d$. To see this, set $a_0=0$, and set $a_j=a_{j-1}+r_j-k+1$ for $1\leq j\leq s$. So $a_s=\sum_{i=1}^{s}r_j-s(k-1)=\ell'-s(k-1)$, which is divisible by $d$. If $a_s=0$, then $F$ is a $k$-partite $k$-graph, meaning that $\pi_{\co}(F)=0$. If $a_s\neq 0$, then the relationship between $S_{j-1}$ and $S_j$ tells us that we can choose $d$ numbers from strings $\mathcal{S}_1,\mathcal{S}_2,\ldots,\mathcal{S}_s$ which are pairwise distinct when taken modulo $d$, meaning that $\bigcup_{i=1}^{s}\Gamma_{L_{F}(i_j)}$ contains no cycle and therefore $\pi_{\co}(F)=0$.
\end{proof}

 Given integers $\ell>k\geq3$, let $g(\ell,k)$ be the minimum integer $s$ such that $C_{\ell,s}^{(k)-}$ admits a $(k-1,1)$-partition $V_1\cup V_2$ with $|V_2|\geq 2$.
 The following lemma determines the value of $g(\ell,k)$.

\begin{lemma}\label{suff2}
Let $\ell>k\geq3$ be integers and $r=\ell(\mod~k)$. Then $g(\ell,k)=k-r$ if $\ell\leq 3k/2$ and $g(\ell,k)=\min\{r,k-r\}$ if $\ell> 3k/2$.
\end{lemma}

\begin{proof}
Let $\ell> k\geq 3$ be integers, $d=\gcd(\ell,k)$ and $r=\ell(\mod ~k)$.
We next show that $g(\ell,k)=k-r$ if $\ell\leq 3k/2$ and $g(\ell,k)=\min\{r,k-r\}$ if $\ell> 3k/2$. To show this, we first consider $(k-1,1)$-partite subgraphs of $C_{\ell}^{(k)}$ with the maximum number of edges.

Let $F$ be a $(k-1,1)$-partite subgraph of $C_{\ell}^{(k)}$, and $V_1\cup V_2$ be a $(k-1,1)$-partition of $V(F)$.
Suppose $V_2=\{i_1,i_2,\ldots,i_s\}$ with $1\leq i_1<i_2<\ldots<i_s\leq\ell$. If $F$ is obtained from $C_{\ell}^{(k)}$ by deleting the edges either containing $\{i_j,i_{j+1}\}$ for some $j\in[s]$  or containing no element in $V_2$, then we say $F$ is a maximal $(k-1,1)$-partite subgraph of $C_{\ell}^{(k)}$ with respect to $V_2$.
For each $j\in[s]$, we call the set $R_j=\{i_{j-1}+1,i_{j-1}+2,\ldots,i_j-1\}$ a piece of $F$. Now we assume that $F$ is a $(k-1,1)$-partite subgraph of $C_{\ell}^{(k)}$ maximizing the number of edges, and then maximizing the number of pieces of size $k-1$.
Then, for any $j\in[s]$, $|R_j|+|R_{j+1}|\geq k-1$ holds, as otherwise the maximal $(k-1,1)$-partite subgraph of $C_{\ell}^{(k)}$ with respect to $V_2\setminus\{i_j\}$ would have more edges than $F$.
Further, we have the following claim, which means that $F$ is obtained from $C_{\ell}^{(k)}$ by deleting consecutive edges.

\begin{claim}\label{piece}
At most one piece of $F$ is not of size $k-1$.
\end{claim}
\begin{poc}
Suppose on the contrary that there are $j,j'\in[s]$ satisfying that $|R_{j}|\neq k-1$ and $j'>j$ is the smallest number such that $|R_{j'}|\neq k-1$.
We may assume that $j'=j+1$ as otherwise we can increase $j$ by considering the maximal $(k-1,1)$-partite subgraph of $C_{\ell}^{(k)}$ with respect to $(V_2\setminus\{i_{j}\})\cup\{i_{j-1}+k\}$.
Assuming, without loss of generality, that $|R_j|\geq |R_{j+1}|$, we reach the following contradiction.
\begin{itemize}
\item If $|R_{j+1}|<k-1<|R_j|$, then the maximal $(k-1,1)$-partite subgraph of $C_{\ell}^{(k)}$ with respect to $(V_2\setminus\{i_j\})\cup\{i_{j}-1\}$ has more edges than $F$.
\item If $|R_j|<k-1$ or $|R_{j+1}|>k-1$, then the maximal $(k-1,1)$-partite subgraph of $C_{\ell}^{(k)}$ with respect to $(V_2\setminus\{i_j\})\cup\{i_{j-1}+k\}$ has more pieces of size $k-1$ while maximizing the number of edges.
\end{itemize}
\end{poc}

Note that if all pieces of $F$ are of size $k-1$, then $k$ divides $\ell$, meaning that $C_{\ell}^{k}$ is $k$-partite.
So $g(\ell,k)=0$ follows from the assumption that $\ell>k$.
Now suppose, by \cref{piece}, that $R_j$ is the only piece of $F$ with $|R_j|\neq k-1$. Then the following hold.
\begin{itemize}
\item If $|R_j|<k-1$, then $|R_j|=r-1$, meaning that $F$ is obtained from $C_{\ell}^{(k)}$ by deleting the $k-r$ edges $e_{i_j-k+1}, e_{i_j-k+2},\ldots, e_{i_{j-1}}$.
\item If $|R_j|>k-1$, then $|R_j|=k+r-1$, meaning that $F$ is obtained from $C_{\ell}^{(k)}$ by deleting the $r$ edges $e_{i_{j-1}+1}, e_{i_{j-1}+1},\ldots, e_{i_{j}-k}$.
\end{itemize}

\noindent Note that the above actually tells us that we can make $C_{\ell}^{(k)}$ $(k-1,1)$-partite by either deleting $r$ consecutive edges or deleting $k-r$ consecutive edges.
In particular, we conclude that $F$ has $\ell-\min\{r,k-r\}$ edges.
If $\ell> 3k/2$, then $|V_2|\geq 2$ as $F$ has more than $3k/2-\min\{r,k-r\}\geq k$ edges. Therefore, $g(\ell,k)=\min\{r,k-r\}$ if $\ell>3k/2$.

For $k<\ell\leq 3k/2$, let $F'$ be a maximum $(k-1,1)$-partite subgraph of $C_{\ell}^{(k)}$ with at least two pieces, which maximizes the number of pieces of size $k-1$. Similarly, denote by $R'_1,R'_2,\ldots,R'_s$ the pieces of $F'$.
If $s\geq 3$, then we similarly have $|R'_j|+|R'_{j+1}|\geq k-1$ for any $j\in[s]$, implying that $\ell>3k/2$, a contradiction. So $F'$ has exactly two pieces.  Note that the size of $V_2$ does not change in the proof of \cref{piece}. Then, by the same argument, we know that $F'$ has one piece of size $k-1$ and the other piece of size $r-1$, implying that
$g(\ell,k)=k-r$ as desired.
\end{proof}

\begin{proof}[Proof of \cref{tightcycle}]
We proceed by induction on $k$. One can easily verify that \cref{tightcycle} holds for $k=3$ by the result of Piga, Sales and Sch\"{u}lke  \cite{piga2022codegree}. Now suppose that $k\geq 4$ and \cref{tightcycle} holds for $k-1$.
Let $f(\ell,k)$ be the smallest integer $s$ such that $\pi_{\co}(C_{\ell,s}^{(k)-})=0$. It follows from Lemmas \ref{suff1} and \ref{suff2} that $f(\ell,k)\leq g(\ell,k)$. We next show that $f(\ell,k)\geq g(\ell,k)$, and thus finish the proof.

Let $r=\ell(\mod~k)$ and suppose that $\pi_{\co}(C_{\ell,s}^{(k)-})=0$. Since $C_{\ell,s}^{(k)-}$ is a tight $k$-graph, it follows from \cref{tightconn} that $C_{\ell,s}^{(k)-}$ is $(k-1,1)$-partite. Hence, $f(\ell,k)\geq g(\ell,k)$ for $\ell>3k/2$, as $g(\ell,k)=\min\{r,k-r\}\leq k/2$ and the degree of every vertex of $C_{\ell,s}^{(k)-}$ is at most $k$. Now suppose that $\ell\leq 3k/2$.
If $s<g(\ell,k)$, then $C_{\ell,s}^{(k)-}$ admits a $(k-1,1)$-partition $V_1\cup V_2$ with $|V_2|=1$, but no $(k-1,1)$-partition $U_1\cup U_2$ with $|U_2|\geq2$. Let $v$ be the vertex in $V_2$. Then one can easily see that $L_F(v)$ is isomorphic to $C_{\ell-1,t}^{(k-1)-}$ for some integer $t$. Therefore, $\pi_{\co}(C_{\ell-1,t}^{(k-1)-})=\pi_{\co}(L_F(v))=0$ by \cref{tightconn}. By the induction hypothesis, $L_F(v)$ admits a $(k-2,1)$-partition $U_1\cup U_2$ (of $V_1$) with $|U_2|\geq2$. Therefore, $(U_1\cup V_2)\cup U_2$ is a $(k-1,1)$-partition of  $C_{\ell,s}^{(k)-}$ with $|U_2|\geq 2$, which is a contradiction.
\end{proof}

\medskip
\noindent{\bf Acknowledgements.~}
This work was completed in December 2025, and no AI tools were used for any aspect of the mathematics of this works.
While we were preparing this manuscript, we learned that Lin and Zhou have obtained a complete characterization of $k$-graphs with zero $\ell$-degree Tur\'an density for all $k>\ell\geq 2$.
The first author would like to thank Haotian Yang for early discussions on Lemmas \ref{embedding} and \ref{embed}.

\bibliographystyle{abbrv}
\bibliography{reference.bib}

@article{James,
  author    = {Sarkies, James},
  title     = {Hypergraphs of arbitrary uniformity with vanishing codegree {Tur{\'a}n} density},
  journal   = {SIAM Journal on Discrete Mathematics},
  volume    = {40},
  number    = {3},
  year      = {2026},
  pages     = {1239--1251},
  doi       = {10.1137/25M1749153}
}

@misc{DingLiuYang,
  author    = {Ai, Jiangdong and Ding, Laihao and Liu, Hong and Yang, Haotian},
  title     = {Vanishing orders, suspensions and zero degree {Tur{\'a}n} densities},
  year      = {2026},
  note      = {arXiv:2603.05973}
}

@misc{klayer,
  author    = {Yang, Jiabao and Fang, Xiaona and Chen, Yaojun},
  title     = {Any $k$-graph with zero $\ell$-degree {Tur{\'a}n} density is layered},
  year      = {2026},
  note      = {arXiv:2608.18542}
}

@misc{3layer,
  author    = {King, Dylan and Piga, Sim\'on and Sales, Marcelo and Sch\"ulke, Bjarne},
  title     = {Characterizing {$3$}-graphs with degenerate codegree {Tur{\'a}n} density},
  year      = {2026},
  note      = {arXiv:2610.36273}
}

@article{partite,
  author    = {Erd\H{o}s, Paul},
  title     = {On extremal problems of graphs and generalized graphs},
  journal   = {Israel Journal of Mathematics},
  volume    = {2},
  number    = {3},
  year      = {1964},
  pages     = {183--190}
}

@article{ramsey,
  author    = {Ramsey, Frank Plumpton},
  title     = {On a problem of formal logic},
  journal   = {Proceedings of the London Mathematical Society (2)},
  volume    = {30},
  number    = {1},
  year      = {1930},
  pages     = {264--286},
  doi       = {10.1112/plms/s2-30.1.264}
}

@article{3-cycle-turan,
  author    = {{Kam\v{c}ev}, Nina and Letzter, Shoham and Pokrovskiy, Alexey},
  title     = {The {Tur{\'a}n} density of tight cycles in three-uniform hypergraphs},
  journal   = {International Mathematics Research Notices},
  volume    = {2024},
  number    = {6},
  year      = {2024},
  pages     = {4804--4841}
}

@article{minus-luo,
  author    = {Balogh, J\'{o}zsef and Luo, Haoran},
  title     = {{Tur{\'a}n} density of long tight cycle minus one hyperedge},
  journal   = {Combinatorica},
  volume    = {44},
  year      = {2024},
  pages     = {949--976}
}

@article{4-cycle-turan,
  author    = {Sankar, Maya},
  title     = {The {Tur{\'a}n} density of 4-uniform tight cycles},
  journal   = {Advances in Combinatorics},
  year      = {2026}
}

@article{ding20243,
  author    = {Ding, Laihao and Lamaison, Ander and Liu, Hong and Wang, Shuaichao and Yang, Haotian},
  title     = {On {$3$}-graphs with vanishing codegree {Tur{\'a}n} density},
  journal   = {Journal of the London Mathematical Society (2)},
  volume    = {112},
  number    = {3},
  year      = {2025},
  pages     = {e70281},
  doi       = {10.1112/jlms.70281}
}

@article{erdosreward,
  author    = {Erd\H{o}s, Paul},
  title     = {On the combinatorial problems which {I} would most like to see solved},
  journal   = {Combinatorica},
  volume    = {1},
  year      = {1981},
  pages     = {25--42}
}

@article{positive,
  author    = {Halfpap, Anastasia and Lemons, Nathan and Palmer, Cory},
  title     = {Positive co-degree density of hypergraphs},
  journal   = {Journal of Graph Theory},
  volume    = {110},
  number    = {2},
  year      = {2025},
  pages     = {209--222},
  doi       = {10.1002/jgt.23260}
}

@article{mubayi2007co,
  author    = {Mubayi, Dhruv and Zhao, Yi},
  title     = {Co-degree density of hypergraphs},
  journal   = {Journal of Combinatorial Theory, Series A},
  volume    = {114},
  number    = {6},
  year      = {2007},
  pages     = {1118--1132}
}

@article{MaRong,
  author = {Ma, Jie and Rong, Mingyuan},
  title = {The codegree {Tur\'{a}n} density of tight cycles},
  journal = {Journal of the London Mathematical Society (2)},
  volume = {114},
  number = {3},
  pages = {e70711},
  year = {2026},
  doi = {10.1112/jlms.70711}
}

@article{piga2023hypergraphs,
  author    = {Piga, Sim{\'o}n and Sch{\"u}lke, Bjarne},
  title     = {Hypergraphs with arbitrarily small codegree {Tur{\'a}n} density},
  journal   = {Bulletin of the London Mathematical Society},
  volume    = {58},
  number    = {4},
  year      = {2026},
  pages     = {e70348},
  doi       = {10.1112/blms.70348}
}

@article{tightcycle,
  author    = {Piga, Sim{\'o}n and Sanhueza-Matamala, Nicol{\'a}s and Schacht, Mathias},
  title     = {The codegree {Tur{\'a}n} density of 3-uniform tight cycles},
  journal   = {Journal of Combinatorial Theory, Series B},
  volume    = {176},
  year      = {2026},
  pages     = {1--6},
  doi       = {10.1016/j.jctb.2025.07.007}
}

@article{Ma,
  author    = {Ma, Jie},
  title     = {On codegree {Tur{\'a}n} density of the 3-uniform tight cycle {$C_{11}$}},
  journal   = {Communications in Mathematics and Statistics},
  year      = {2026},
  doi       = {10.1007/s40304-025-00493-y},
  note      = {Published online}
}

@article{K43-codegree,
  author    = {Falgas-Ravry, Victor and Pikhurko, Oleg and Vaughan, Emil and Volec, Jan},
  title     = {The codegree threshold of {$K_4^-$}},
  journal   = {Journal of the London Mathematical Society (2)},
  volume    = {107},
  number    = {4},
  year      = {2023},
  pages     = {1660--1691}
}

@article{mubayi2005co,
  author    = {Mubayi, Dhruv},
  title     = {The co-degree density of the Fano plane},
  journal   = {Journal of Combinatorial Theory, Series B},
  volume    = {95},
  number    = {2},
  year      = {2005},
  pages     = {333--337}
}

@article{falgas2015codegree,
  author    = {Falgas-Ravry, Victor and Marchant, Edward and Pikhurko, Oleg and Vaughan, Emil R},
  title     = {The codegree threshold for 3-graphs with independent neighborhoods},
  journal   = {SIAM Journal on Discrete Mathematics},
  volume    = {29},
  number    = {3},
  year      = {2015},
  pages     = {1504--1539}
}

@article{piga2022codegree,
  author    = {Piga, Sim{\'o}n and Sales, Marcelo and Sch{\"u}lke, Bjarne},
  title     = {The codegree {Tur{\'a}n} density of tight cycles minus one edge},
  journal   = {Combinatorics, Probability and Computing},
  volume    = {32},
  number    = {6},
  year      = {2023},
  pages     = {881--884}
}

@article{K43nagle,
  author    = {Czygrinow, Andrzej and Nagle, Brendan},
  title     = {A note on codegree problems for hypergraphs},
  journal   = {Bulletin of the Institute of Combinatorics and its Applications},
  volume    = {32},
  year      = {2001},
  pages     = {63--69}
}

@article{K43-nagle,
  author    = {Nagle, Brendan},
  title     = {{Tur{\'a}n}-related problems for hypergraphs},
  journal   = {Congressus Numerantium},
  volume    = {136},
  year      = {1999},
  pages     = {119--128}
}

\end{document}